\documentclass[12pt,a4paper]{article}
\usepackage[T1]{fontenc}
\usepackage{iftex}
\ifPDFTeX
  \usepackage[utf8]{inputenc}
\fi
\usepackage{lmodern}
\usepackage[left=2.2cm,right=2.2cm,top=2.5cm,bottom=2.5cm]{geometry}
\usepackage{amsmath,amssymb,amsthm}
\usepackage{microtype}
\usepackage{titlesec}
\usepackage{tikz}
\usetikzlibrary{arrows.meta}
\usepackage[font=small,labelfont=bf,labelsep=period,skip=6pt]{caption}
\definecolor{routeblue}{RGB}{24,76,135}
\definecolor{routered}{RGB}{161,46,45}
\tikzset{
  vertex/.style={circle,fill=black,inner sep=0pt,minimum size=4.2pt},
  edge line/.style={draw=black!72,line width=.72pt,line cap=round},
  highlight/.style={draw=routeblue,line width=1.85pt,line join=round},
  directed/.style={-{Stealth[length=5.1pt,width=4.4pt]},
                   shorten >=2.2pt,shorten <=1.9pt},
  red path/.style={directed,draw=routered,line width=1.03pt},
  blue path/.style={directed,draw=routeblue,line width=1.12pt,
                    dash pattern=on 3.7pt off 2.2pt}
}
\usepackage[hidelinks,hyperfootnotes=false]{hyperref}
\titleformat{\section}{\large\bfseries}{\thesection.}{.75em}{}
\newtheorem{theorem}{Theorem}
\newtheorem{citedtheorem}{Theorem}

\newtheorem{conjecture}{Conjecture}
\newtheorem{corollary}{Corollary}
\newtheorem{claim}{Claim}
\newtheorem{lemma}{Lemma}
\theoremstyle{remark}
\newtheorem*{remark}{Remark}

\DeclareRobustCommand{\resultref}[1]{\textcolor{blue}{\autoref{#1}}}
\DeclareRobustCommand{\secref}[1]{Section~\textcolor{red}{\ref{#1}}}
\newcommand{\out}{\delta^+}
\newcommand{\inn}{\delta^-}
\newcommand{\num}[1]{[#1]}
\newcommand{\uvpath}{\ensuremath{(u,v)}-path}
\newcommand{\uvpaths}{\ensuremath{(u,v)}-paths}

\begin{document}
\title{Packing paths in digraphs and the Beineke--Harary conjecture}
\author{Hongxi Liu\textsuperscript{1}\quad and\quad  Leilei Zhang\textsuperscript{2,3,}\thanks{Corresponding author.}}
\newcommand{\affiliations}{%
  \textsuperscript{1}\,Department of Mathematics, East China Normal University, Shanghai 200241, China\\
  \textsuperscript{2}\,Faculty of Environment and Information Sciences, Yokohama National University, Yokohama, Japan\\
  \textsuperscript{3}\,School of Mathematics and Statistics, Key Laboratory of Nonlinear Analysis \& Applications\\
 (Ministry of Education), Central China Normal University, Wuhan, China}
\date{}
\begingroup
\makeatletter
\renewcommand{\@maketitle}{%
  \begin{center}
    {\LARGE\leftskip=.13\linewidth plus 1fil\rightskip=\leftskip\@title\par}
    \vspace{.6em}
    {\large\@author\par}
    \vspace{.35em}
    {\linespread{1.08}\footnotesize\affiliations\par}
  \end{center}%
}
\makeatother
\maketitle
\renewcommand{\thefootnote}{}
\linespread{1.03}\selectfont
\footnotetext{ \setlength{\parindent}{1.8em}  The research of the first author was supported by the NSFC grant~12271170  and Science and Technology Commission of Shanghai Municipality (STCSM) grant~22DZ2229014.
  \par  The research of the second author was supported by the National Natural Science Foundation  of China (Grant Nos.~12601664, 12571365), JSPS KAKENHI (Grant No.~25KF0036),  the Hubei Provincial Natural Science Foundation of China (Grant No.~2025AFB309),  the China Postdoctoral Science Foundation (Grant No.~2025M773113), and  the Fundamental Research Funds for the Central Universities, Central China Normal University  (Grant No.~CCNU24XJ026).  \par  \emph{E-mail addresses:}\ \href{mailto:hongxiliu1@163.com}{hongxiliu1@163.com} (H.~Liu),  \href{mailto:leilei-zhang-gt@outlook.com}{leilei-zhang-gt@outlook.com} (L.~Zhang)} \endgroup\vspace{-1.1em}

\begin{abstract}
\linespread{1.08}\selectfont
A central question in mixed connectivity is what cuts that combine vertex and edge deletions imply about the existence of disjoint paths. In these paper, we prove the 1967 conjecture of Beineke and Harary on mixed connectivity in the stronger form proposed by Enomoto and Kaneko. A pair \((k,\ell)\) is a connectivity pair for distinct vertices \(u\) and \(v\) if deleting \(k\) other vertices and \(\ell\) remaining edges separates them, and neither count can be reduced without increasing the other. We show that for every such pair with $\ell\ge 1$, there are \(k+\ell\) pairwise edge-disjoint \((u,v)\)-paths, of which \(k+1\) are pairwise internally vertex-disjoint. Both bounds are simultaneously sharp.


\end{abstract}
\vspace{-1em}

\section{Introduction}

In 1927, Menger~\cite{Men} proved that for two nonadjacent vertices $u$ and $v$, the minimum size of a $(u,v)$-vertex cut equals the maximum number of internally vertex-disjoint \uvpaths. Here \uvpaths\ are \emph{internally vertex-disjoint} if no two share a vertex other than $u$ or $v$. The edge version of Menger's theorem~\cite{BM} gives the corresponding equality for edge cuts and edge-disjoint paths. See~\cite{AB,CCLS,Joo} for variants of Menger's theorem in finite and infinite digraphs and~\cite{AHJKW,GP,HNST,NSS} for recent variants with distance constraints on the paths. If a cut contains both vertices and edges, what can we say about these two kinds of disjointness in a single family of paths?

All graphs and digraphs are finite and loopless. Paths have no repeated vertices, and we distinguish parallel edges and arcs when specifying a path. For a finite set $X$, let $|X|$ denote its cardinality. A graph $G$ has vertex set $V(G)$ and edge set $E(G)$, and a digraph $D$ has vertex set $V(D)$ and arc set $A(D)$. The same notation applies to paths. The degree of a vertex $w$ in $G$ is denoted by $d_G(w)$. Deleting a vertex set $X$ or an edge set $F$ from $G$ yields $G-X$ or $G-F$, respectively.

In 1967, Beineke and Harary~\cite{BH} introduced connectivity pairs to study such cuts. Let $u$ and $v$ be distinct vertices of a graph $G$. A \emph{separating pair} for $u$ and $v$ is a pair $(X,F)$ with $X\subseteq V(G)\setminus\{u,v\}$ and $F\subseteq E(G-X)$ such that $G-X-F$ contains no \uvpath. A pair $(k,\ell)$ of nonnegative integers is a \emph{connectivity pair} for $u$ and $v$ if some separating pair has $|X|=k$ and $|F|=\ell$, and none has $|X|\le k$ and $|F|\le\ell$ with at least one inequality strict. Beineke and Harary originally stated
the following as a theorem.

\begin{conjecture}[{Beineke--Harary~\cite[Theorem~2]{BH}}]\label{conj:BH}
If $(k,\ell)$ is a connectivity pair for $u$ and $v$ in $G$, then $G$ contains $k+\ell$ edge-disjoint \uvpaths\ of which $k$ are internally vertex-disjoint.
\end{conjecture}

In 1979, Mader~\cite{Mad} pointed out a gap in the proof of Beineke and Harary. In 1984, Xu~\cite[p.~17]{Xu} proposed an inductive proof of \resultref{conj:BH}. For fixed $u,v$ and $0\le k\le |V(G)|-2$, let $f_G(k)$ be the minimum $|F|$ over separating pairs $(X,F)$ with $|X|=k$. Xu's induction requires a shortest \uvpath\ $P$ satisfying $f_{G-E(P)}(k)\ge f_G(k)-1$.

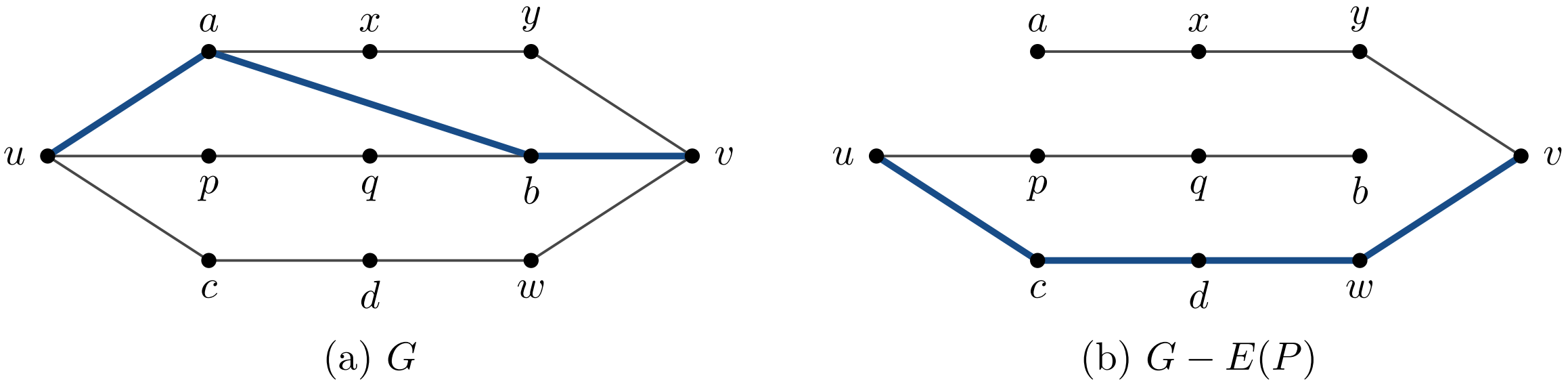
\begin{figure}[!htbp]
\centering
\begin{tikzpicture}[font=\small]
  \foreach \panel/\offset in {0/0,1/8.1}{
    \begin{scope}[xshift=\offset cm]
      \coordinate (u) at (0,0);
      \coordinate (v) at (6.3,0);
      \foreach \i/\topv/\midv/\botv in {1/a/p/c,2/x/q/d,3/y/b/w}{
        \coordinate (\topv) at (1.575*\i,1.02);
        \coordinate (\midv) at (1.575*\i,0);
        \coordinate (\botv) at (1.575*\i,-1.02);
      }
      \draw[edge line] (a)--(x)--(y)--(v) (u)--(p)--(q)--(b);
      \ifnum\panel=0
        \draw[edge line] (u)--(c)--(d)--(w)--(v);
        \draw[highlight] (u)--(a)--(b)--(v);
        \node at (3.15,-1.99) {(a) $G$};
      \else
        \draw[highlight] (u)--(c)--(d)--(w)--(v);
        \node at (3.15,-1.99) {(b) $G-E(P)$};
      \fi
      \foreach \name in {u,a,x,y,v,p,q,b,c,d,w}
        \node[vertex] at (\name) {};
      \node[left=2pt] at (u) {$u$};
      \node[right=2pt] at (v) {$v$};
      \foreach \name in {a,x,y}
        \node[above=1.5pt] at (\name) {$\name$};
      \foreach \name in {p,q,b,c,d,w}
        \node[below=1.5pt] at (\name) {$\name$};
    \end{scope}
  }
\end{tikzpicture}
\caption{Deleting the edges of the unique shortest \uvpath\ $uabv$ leaves only $ucdwv$.}
\label{fig:shortest}
\end{figure}

Figure~\ref{fig:shortest} shows why this step can fail. The three internally vertex-disjoint paths $uaxyv$, $upqbv$ and $ucdwv$ in (a) give $|X|+|F|\ge3$ for every separating pair. Deleting $c$ and the edges $ua,up$ separates $u$ from $v$, so $(1,2)$ is a connectivity pair and $f_G(1)=2$. The unique shortest \uvpath\ is $P=uabv$. In $G-E(P)$,
deleting $c$ alone suffices, so $f_{G-E(P)}(1)=0<1=f_G(1)-1$.

In 1991, Egawa, Kaneko and Matsumoto gave a common generalization of the vertex and edge versions of Menger's theorem. Following their terminology, we call the union of $n$ distinct, pairwise internally vertex-disjoint \uvpaths\ a \emph{$(u,v)$-$n$-fan}, or simply an \emph{$n$-fan} when $u$ and $v$ are fixed. In a digraph, the paths are directed from
$u$ to $v$ and edges are understood to be arcs.

\begin{citedtheorem}[{Egawa--Kaneko--Matsumoto~\cite[pp.~71--72]{EKM}}]\label{thm:EKM}
Let $G$ be a finite loopless multigraph or multidigraph of order at least two, let $u$ and $v$ be distinct vertices of $G$, and let $\lambda$ and $n$ be positive integers. The following are equivalent.
\begin{itemize}
\setlength{\itemsep}{1pt}
\setlength{\parsep}{0pt}
\item[\rm (i)] $G$ contains $\lambda$ pairwise edge-disjoint
$(u,v)$-$n$-fans.
\item[\rm (ii)] For every integer $j$ with
$0\le j\le\min\{n-1,|V(G)|-2\}$ and every set
$X\subseteq V(G)\setminus\{u,v\}$ of size $j$, the graph $G-X$ is
$\lambda(n-j)$-edge-connected from $u$ to $v$. That is, deleting
fewer than $\lambda(n-j)$ edges from $G-X$ leaves a \uvpath.
\end{itemize}
\end{citedtheorem}

Thus all $\lambda n$ paths are edge-disjoint, and paths in different fans may share internal vertices. Taking $n=1$ gives the edge version of Menger's theorem, and taking $\lambda=1$ gives the vertex version for nonadjacent $u$ and $v$. For an undirected graph, condition~{\rm (ii)} is equivalent to requiring $\lambda|X|+|F|\ge\lambda n$ for every separating pair $(X,F)$ for $u$ and $v$. Indeed, for $|X|<n$ this says that at least $\lambda(n-|X|)$ edges are needed to separate $u$ from $v$ in $G-X$, and for $|X|\ge n$ the inequality holds automatically.

When $\ell=0$, \resultref{conj:BH} follows from Menger's theorem. When $\ell\ge1$, no set of at most $k$ vertices other than $u$ and $v$ separates them. Thus, if $u$ and $v$ are nonadjacent, Menger's theorem gives $k+1$ internally vertex-disjoint \uvpaths. Can we choose these $k+1$ paths as part of a family of $k+\ell$ edge-disjoint \uvpaths? In 1994, Enomoto and Kaneko proposed the following strengthening.

\begin{conjecture}[Enomoto--Kaneko~\cite{EK}]\label{conj:EK}
If $\ell\ge1$ and $(k,\ell)$ is a connectivity pair for $u$ and $v$ in $G$, then $G$ contains $k+\ell$ edge-disjoint \uvpaths\ of which $k+1$ are \mbox{internally vertex-disjoint}.
\end{conjecture}

For $k,\ell\ge1$, write $k+\ell=ak+b$ with $1\le b\le k$. \resultref{thm:EKM} yields \resultref{conj:BH} when $a+b\ge k$. Indeed, by~\eqref{eq:mixed}, adding $k-b\le a$ edges joining $u$ and $v$ gives $a+1$ edge-disjoint $k$-fans, at least one of which avoids all the new edges.

For \resultref{conj:EK}, write $k+\ell=q(k+1)+h$ with $1\le h\le k+1$. Enomoto and Kaneko~\cite{EK} used \resultref{thm:EKM} to prove \resultref{conj:EK} when $q+h>k$. For $\ell=2$ and $k\ge2$, however, $q=h=1$, so $q+h\le k$. In 2024, Johann, Krumke and Streicher~\cite{JKS} proved \resultref{conj:EK} for $\ell=2$ and every $k$. They also proved it for all graphs of treewidth at most three. Despite these partial results, both \resultref{conj:BH} and \resultref{conj:EK} remained
open in general.

We prove \resultref{conj:EK} completely by a more general theorem on packing paths in digraphs. Our proof allows us to reroute paths already chosen. Number the desired paths so that the first $k+1$ are internally vertex-disjoint. Each edge may be used at most once among all $k+\ell$ paths, whereas each internal vertex may be used at most once among the first $k+1$. This suggests assigning to each arc both a capacity and a set of indices specifying which paths count towards that capacity.

For a positive integer $m$, write $\num m=\{1,\ldots,m\}$, and set $\num0=\emptyset$. In a digraph $D$, fix a \emph{source} $u$ and \emph{sinks} $v_1,\ldots,v_m\in V(D)\setminus\{u\}$, possibly repeated. Arcs may enter $u$ or leave a sink. An indexed family of directed paths may contain the same path more than once. For $S\subseteq V(D)$, let $\out_D(S)$ and $\inn_D(S)$ denote the sets of arcs leaving and entering $S$, respectively. A path enters $S$ if it uses an arc of $\inn_D(S)$. Put $T(S)=\{i\in\num m:v_i\notin S\}$. We call $S$ a \emph{source side} if $u\in S$ and $T(S)\ne\emptyset$.

\begin{theorem}\label{thm:main}
Let $D,u,v_1,\ldots,v_m$ be as above. For each $a\in A(D)$, let $I(a)\subseteq\num m$ and let $c(a)$ be a positive integer. Suppose that for every source side $S$ there is a set $J\subseteq\num m$ containing $\min T(S)$ such that
\begin{equation}\label{eq:cut}
    \sum_{\substack{a\in\out_D(S)\\ I(a)\subseteq J}} c(a)
    \ \ge\ |J\cap T(S)|.
\end{equation}
Then $D$ contains a $(u,v_i)$-path $P_i$ for each $i\in\num m$
such that
\begin{equation}\label{eq:path}
    \big|\{i\in I(a):a\in A(P_i)\}\big|\le c(a)
    \qquad\text{for every }a\in A(D).
\end{equation}
\end{theorem}

The set $J$ in~\eqref{eq:cut} may depend on $S$. If all sinks coincide and $I(a)=\num m$ for every arc $a$, then~\eqref{eq:cut} forces $J=\num m$ and reduces to $\sum_{a\in\out_D(S)}c(a)\ge m$. Taking $c(a)=1$ for every arc gives the arc version of Menger's theorem.

To prove \resultref{conj:EK}, we apply \resultref{thm:main} with a common sink and unit capacities. We take $I(a)=\num{k+\ell}$ for arcs representing edges and $I(a)=\num{k+1}$ for arcs representing internal vertices. This yields the following corollary.

\begin{corollary}\label{cor:BH}
Let $u$ and $v$ be distinct vertices of a graph $G$, and let $(k,\ell)$ be a connectivity pair for $u$ and $v$ in $G$ with $\ell\ge1$. Then $G$ contains pairwise edge-disjoint \uvpaths\ $P_1,\ldots,P_{k+\ell}$ such that $P_1,\ldots,P_{k+1}$ are pairwise internally vertex-disjoint.
\end{corollary}

\begin{figure}[!htbp]
\centering
\begin{tikzpicture}[font=\small,x=2.85cm,y=1.02cm,line cap=round,line join=round]
  \coordinate (u) at (0,0);
  \coordinate (v) at (4,0);
  \coordinate (b1) at (2,1);
  \coordinate (b2) at (2,-1);
  \draw[black!40,fill=black!5,line width=.45pt,rounded corners=5pt]
    (1.88,-1.26) rectangle (2.12,1.26);
  \foreach \i in {1,2,3}{
    \coordinate (a\i) at (1,2-\i);
    \coordinate (c\i) at (3,2-\i);
    \foreach \j in {1,2}
      \draw[black!32,line width=.55pt] (a\i)--(b\j)--(c\i);
  }
  \draw[highlight] (u)--(a1)--(b1)--(c1)--(v);
  \draw[highlight] (u)--(a3)--(b2)--(c3)--(v);
  \draw[routered,line width=1.5pt,dash pattern=on 4pt off 2.6pt]
    (u)--(a2)--(b1)--(c2)--(v);
  \foreach \name in {u,a1,a2,a3,b1,b2,c1,c2,c3,v}
    \node[vertex] at (\name) {};
  \node[left=2pt] at (u) {$u$};
  \node[right=2pt] at (v) {$v$};
  \foreach \i/\layer in {1/A,2/B,3/C}
    \node at (\i,1.6) {$\layer$};
\end{tikzpicture}
\caption{Both bounds in \resultref{cor:BH} are attained for
$(k,\ell)=(1,2)$. The two bold solid paths are internally vertex-disjoint.
Together with the dashed path they form three edge-disjoint \uvpaths.}
\label{fig:sharp}
\end{figure}
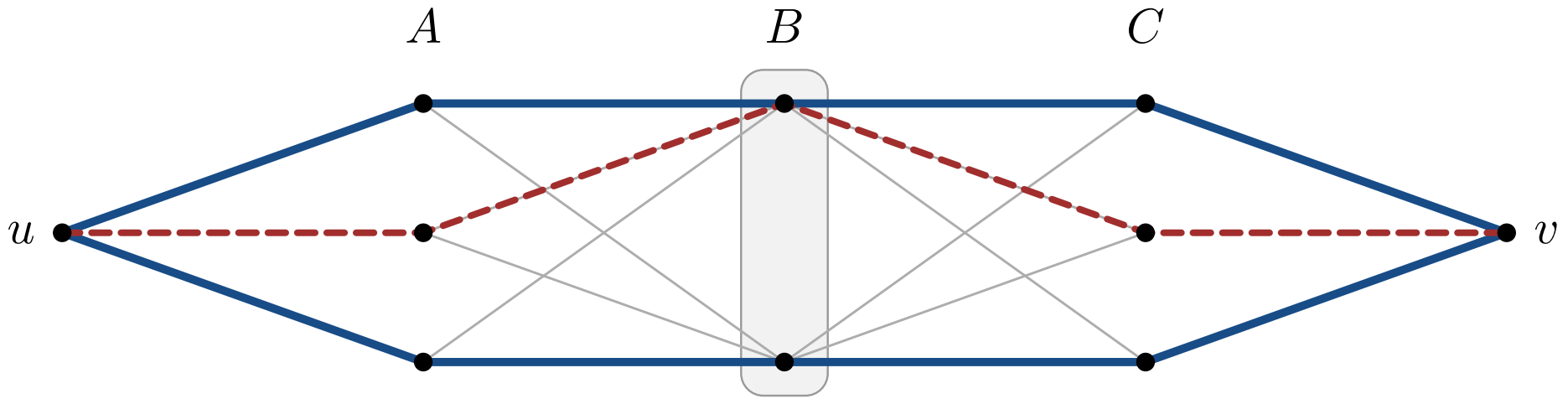

\begin{remark}
Both bounds in \resultref{cor:BH} are simultaneously sharp. Take five disjoint sets $\{u\},A,B,C,\{v\}$ in this order, where $|A|=|C|=k+\ell$ and $|B|=k+1$. Join all pairs of vertices in consecutive sets and add no other edges. Figure~\ref{fig:sharp} shows the case $(k,\ell)=(1,2)$.

Deleting $k$ vertices of $A$ and the remaining $\ell$ edges at $u$ separates $u$ from $v$. Conversely, after deleting any $i\le k$ vertices other than $u,v$, we can fix a surviving vertex $x\in B$ and find $k+\ell-i$ edge-disjoint paths $uaxcv$ by choosing distinct vertices $a\in A$ and distinct vertices $c\in C$. Thus $(k,\ell)$ is a connectivity pair. At most $k+\ell$ paths can be edge-disjoint since $d_G(u)=k+\ell$, and at most $k+1$ can be internally vertex-disjoint since every \uvpath\ meets $B$.
\end{remark}

\resultref{thm:EKM} characterizes the existence of edge-disjoint fans of equal size. By allowing each arc to count a prescribed set of paths, \resultref{thm:main} yields \resultref{cor:BH}, which guarantees one $(k+1)$-fan and $\ell-1$ further \uvpaths, all pairwise edge-disjoint, for every connectivity pair $(k,\ell)$ with $\ell\ge1$. For related work on mixed separators, edge-disjoint paths and single-source unsplittable flows, see~\cite{BC,CK,IY,TVKZ}.

\secref{sec:proof} contains the proof of \resultref{thm:main}, and
\secref{sec:sets} examines a special case. \secref{sec:mixed} derives
\resultref{cor:BH}, and \secref{sec:more} presents two further applications.

\section{Proof of \autoref{thm:main}}\label{sec:proof}

For brevity, we now write \emph{internally disjoint} for
\emph{internally vertex-disjoint}.

For $L\subseteq\num m$, an indexed family $(P_i)_{i\in L}$ is \emph{admissible} if each $P_i$ is a $(u,v_i)$-path and, for every arc $a$, at most $c(a)$ of the paths with indices in $L\cap I(a)$ use $a$. For vertices $x,y$ occurring in this order on a path $P$, let $P[x,y]$ denote the segment of $P$ from $x$ to $y$.

We construct the paths in the order $P_m,P_{m-1},\ldots,P_1$. Fix $j\in\num m$ and suppose that $P_{j+1},\ldots,P_m$ form an admissible family, empty when $j=m$. We shall extend this family by a $(u,v_j)$-path $P_j$, possibly rerouting some of the paths while preserving their indices and ends.

This order of construction allows us to use the requirement $\min T(S)\in J$ in \resultref{thm:main}. Whenever $u\in S$ and $v_j\notin S$, we have $j\in T(S)$ and hence $\min T(S)\le j$. Thus $J$ contains an index for which we have yet to choose a path.

For this fixed $j$, call any admissible family $C=(P_{j+1},\ldots,P_m)$ a \emph{state}. For $a\in A(D)$, put $B_C(a)=\{i:j<i\le m,\ a\in A(P_i)\}$. This set records the indices of all paths in $C$ containing $a$. Only the indices in $B_C(a)\cap I(a)$ count towards the capacity of $a$. We say that $a$ is \emph{saturated} in $C$ if $|B_C(a)\cap I(a)|=c(a)$.

Let $D_C$ be the spanning subdigraph of $D$ obtained by deleting all arcs saturated in $C$, and let $R_C$ be the set of vertices reachable from $u$ in $D_C$, including $u$ itself. Every arc $xy\in\out_D(R_C)$ is saturated in $C$. Indeed, if $xy$ were in $D_C$, we could extend a $(u,x)$-path in $D_C$ by $xy$ to reach $y$, contrary to $y\notin R_C$.

If $v_j\in R_C$, choose a $(u,v_j)$-path $P_j$ in $D_C$. Each arc $a$ on $P_j$ is unsaturated. Since $c(a)$ is an integer, we have $|B_C(a)\cap I(a)|\le c(a)-1$. Adding $P_j$ increases the count by one if $j\in I(a)$ and leaves it unchanged otherwise. Hence the enlarged family is admissible. Even a saturated arc $a$ could be used if $j\notin I(a)$. We delete all saturated arcs so that we can use the same $D_C$ to reroute any of the paths in $C$.

\begin{figure}[!htbp]
\centering
\begin{tikzpicture}[font=\small,line cap=round,
    reachable/.style={draw=black!48,fill=black!15,line width=.46pt}]
  \foreach \p/\offset in {0/0,1/8.05}{
    \begin{scope}[xshift=\offset cm]
      \coordinate (u) at (0,0);
      \coordinate (y) at (1.80,1.04);
      \coordinate (w) at (1.80,-1.04);
      \coordinate (x) at (3.60,0);
      \coordinate (v) at (5.80,0);
      \ifnum\p=0
        \foreach \z in {u,y,x}\draw[reachable] (\z) circle[radius=5.6pt];
        \draw[red path] (u)--(w);
        \draw[red path] (w)--(x);
        \draw[blue path] (u)--(y);
        \draw[blue path] (y)--(x);
      \else
        \foreach \z in {u,w,x,v}\draw[reachable] (\z) circle[radius=5.6pt];
        \draw[blue path] (u)--(w);
        \draw[blue path] (w)--(x);
        \draw[red path] (u)--(y);
        \draw[red path] (y)--(x);
      \fi
      \draw[red path] (x)--(v);
      \draw[blue path] (w) .. controls (3.25,-1.04) and (4.90,-.89) .. (v);
      \foreach \z in {u,y,w,x,v}\node[vertex] at (\z) {};
      \node[left=4pt] at (u) {$u$};
      \node[above=3pt] at (y) {$y$};
      \node[below=3pt] at (w) {$w$};
      \node[above right=2pt] at (x) {$x$};
      \node[right=4pt] at (v) {$v$};
      \node[anchor=base,inner sep=0pt] at (2.90,-2.04)
        {\ifnum\p=0 (a) $C$\else (b) $C'$\fi};
    \end{scope}
  }
\end{tikzpicture}
\caption{Rerouting the solid path $uwxv$ to $uyxv$ as in \resultref{cl:reroute}.
The dashed arcs are unsaturated. The circled vertices form $R_C$ in (a)
and $R_{C'}$ in (b).}
\label{fig:reroute}
\end{figure}
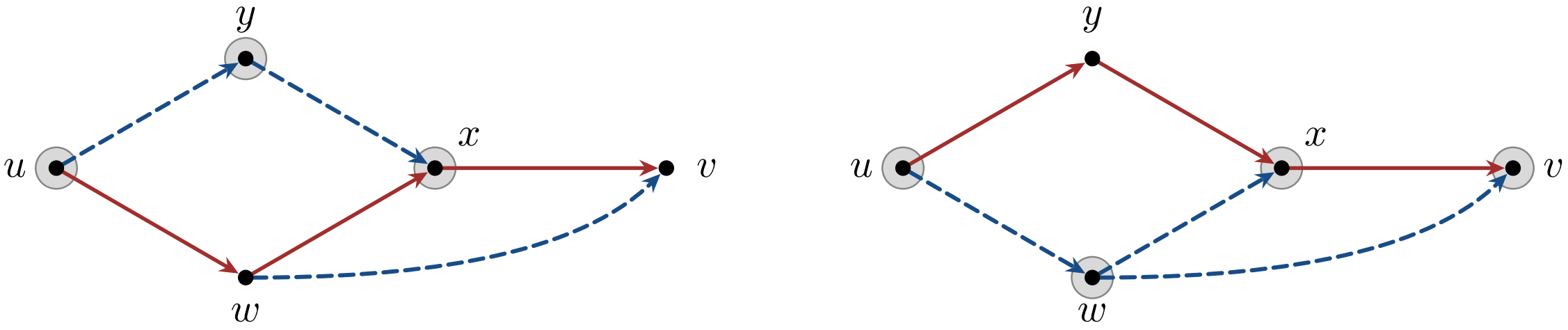

Suppose that $v_j\notin R_C$. Although all arcs leaving $R_C$ are saturated, a single path in $C$ may leave $R_C$ several times. Consider the digraph in Figure~\ref{fig:reroute}(a) with $m=2$, $v_1=v_2=v$ and $A(D)=\{uw,wx,xv,uy,yx,wv\}$. Let $c(a)=1$ and $I(a)=\num2$ for every arc $a$. For $C=(P_2)$ with $P_2=uwxv$, deleting the arcs of $P_2$ leaves $uy,yx,wv$, so $R_C=\{u,y,x\}$. The path $P_2$ leaves $R_C$ along $uw$, re-enters it along $wx$ and leaves it again along $xv$. Hence $B_C(uw)=B_C(xv)=\{2\}$, and summing the capacities of these two arcs counts the same index twice.

We shall show that if $v_j$ remains unreachable after every sequence of reroutings described below, then in some state there is a source side $U$ with $v_j\notin U$ such that all arcs leaving $U$ are saturated and no path of the state enters $U$. Each path then leaves $U$ at most once, so the count has no repetitions.

\begin{claim}\label{cl:reroute}
Suppose that a path $P_i$ in state $C$ enters $R_C$. There is a state $C'$ obtained from $C$ by replacing an initial segment of $P_i$ such that
\begin{equation}\label{eq:change}
    B_{C'}(a)\subseteq B_C(a)
\end{equation}
for every arc $a$ with at least one endpoint outside $R_C$. The inclusion is strict for every arc of $P_i$ entering $R_C$.
\end{claim}

\begin{proof}[Proof of \autoref{cl:reroute}]
Let $x$ be the last vertex of $P_i$ in $R_C$ and choose a $(u,x)$-path $Q$ in $D_C$. For each $z\in V(Q)$ the segment $Q[u,z]$ lies in $D_C$, so $V(Q)\subseteq R_C$. By the choice of $x$, every vertex of $P_i[x,v_i]$ other than $x$ lies outside $R_C$. Thus $V(Q)\cap V(P_i[x,v_i])=\{x\}$, and $P_i'=Q\,P_i[x,v_i]$ is a $(u,v_i)$-path. If $x=v_i$, the last segment is trivial and $P_i'=Q$.

Replace $P_i$ by $P_i'$ and leave the other paths unchanged. The count on an arc can increase only if the arc belongs to $A(P_i')\setminus A(P_i)$. Every such arc $a$ lies on $Q$, since the final segment of $P_i$ was retained. Consequently, $|B_C(a)\cap I(a)|\le c(a)-1$ and the only possible additional index is $i$. The new family is therefore admissible. Denote it by $C'$.

Both ends of every arc of $Q$ lie in the original set $R_C$. Hence an arc with an end outside $R_C$ gains no new index, which proves~\eqref{eq:change}. Moreover, $Q$ lies entirely in $R_C$ and $P_i[x,v_i]$ never re-enters $R_C$. Thus for every arc $a$ of $P_i$ entering $R_C$ we have $B_{C'}(a)=B_C(a)\setminus\{i\}$. This inclusion is strict even when $i\notin I(a)$, which is why we keep track of all indices in $B_C(a)$.
\end{proof}

In Figure~\ref{fig:reroute}, replacing $uwx$ by $uyx$ gives $P_2'=uyxv$ and allows us to add $P_1=uwv$. The unsaturated arcs in $C'$ are $uw,wx,wv$, so $R_{C'}=\{u,w,x,v\}$. The two reachable sets are not nested, since $y\in R_C\setminus R_{C'}$ and $w\in R_{C'}\setminus R_C$. In particular, $uw$ leaves $R_C$ but has both ends in $R_{C'}$. Thus~\eqref{eq:change} need not apply to
the same arc at successive steps.

Form a digraph $\mathcal D$ on the states. For each state $C$ and each path $P_i$ of $C$ entering $R_C$, choose one rerouting as in \resultref{cl:reroute} and add an arc from $C$ to the resulting state $C'$. Since $D$ is finite and paths have no repeated vertices, there are only finitely many choices for each $P_i$, so $\mathcal D$ is finite.

Let $C_0$ be the initial state. Suppose, to the contrary, that $v_j\notin R_C$ for every state $C$ reachable from $C_0$ in $\mathcal D$. Consider the subdigraph induced by these states. Contract each strongly connected component to a vertex, retaining only arcs between distinct components. The resulting digraph is acyclic, since the components on a directed cycle would be mutually reachable. The last vertex of a longest directed path in this finite digraph has out-degree zero. Indeed, an arc leaving that vertex would either extend the path or complete a directed cycle. Let $\mathcal K$ be the corresponding strongly connected component. Every out-neighbour of a state reachable from $C_0$ is itself reachable from $C_0$. Hence no arc of $\mathcal D$ leaves $\mathcal K$.

Put $U=\bigcup_{C\in V(\mathcal K)}R_C$. Each $R_C$ in this union contains $u$ and omits $v_j$, so $U$ is a source side with $j\in T(U)$. By taking the union we ensure that a vertex outside $U$ lies outside $R_C$ for every $C\in V(\mathcal K)$.

Fix an arc $a$ of $D$ with an end outside $U$ and two states
$C_1,C_2$ of $\mathcal K$.
We can apply~\eqref{eq:change} to $a$ at each step along a directed
path in $\mathcal K$ from $C_1$ to $C_2$, giving
$B_{C_2}(a)\subseteq B_{C_1}(a)$. By strong connectivity there is
also a directed path back to $C_1$, giving the opposite inclusion.
Thus $B_C(a)$ is independent of $C$ in $\mathcal K$.

\begin{claim}\label{cl:cut}
In every state of $\mathcal K$, no path enters $U$ and every arc
leaving $U$ is saturated.
\end{claim}

\begin{proof}[Proof of \autoref{cl:cut}]
First let $a=xy\in\inn_D(U)$. Since $y\in U$, there is a state $C\in V(\mathcal K)$ with $y\in R_C$. As $x\notin U$, we have $x\notin R_C$, so $a$ enters $R_C$. If $i\in B_C(a)$, then $P_i$ enters $R_C$ along $a$. By the construction of $\mathcal D$ there is an arc $CC'$ corresponding to a rerouting of this particular path. By \resultref{cl:reroute}, $B_{C'}(a)\subsetneq B_C(a)$. Since no arc leaves $\mathcal K$, the state $C'$ also belongs to $\mathcal K$. This contradicts the equality of the two sets proved above. Hence $B_C(a)=\emptyset$ in every state of $\mathcal K$.

Next let $a=xy\in\out_D(U)$. This time choose $C\in V(\mathcal K)$ with $x\in R_C$. Since $y\notin U$, the arc $a$ leaves $R_C$ and
is therefore saturated in $C$. As $B_C(a)$ is independent of $C$,
the equality $|B_C(a)\cap I(a)|=c(a)$ holds throughout $\mathcal K$.
\end{proof}

Fix a state $C$ of $\mathcal K$. Every path in $C$ starts at $u\in U$.
Between two successive departures from $U$ it would have to enter
$U$, contrary to \resultref{cl:cut}. Thus $P_i$ leaves $U$ exactly
once if $v_i\notin U$ and stays in $U$ if $v_i\in U$. In particular,
the sets $B_C(a)$ for $a\in\out_D(U)$ are pairwise disjoint.

Choose $J$ for $U$ as in~\eqref{eq:cut} and let
$\mathcal A=\{a\in\out_D(U):I(a)\subseteq J\}$. For each
$a\in\mathcal A$, saturation gives $c(a)=|B_C(a)\cap I(a)|$.
If $i\in B_C(a)\cap I(a)$, then $i>j$ and $i\in I(a)\subseteq J$.
Moreover, $P_i$ leaves $U$ along $a$ and cannot return, so
$v_i\notin U$ and $i\in T(U)$.

Finally, put $i_0=\min T(U)$. Since $j\in T(U)$, we have $i_0\le j$.
By the choice of $J$, the index $i_0$ belongs to $J\cap T(U)$.
It follows that $\{i\in J\cap T(U):i>j\}\subsetneq J\cap T(U)$,
whether or not $j\in J$. Combining this with the disjointness
proved above, we obtain
\[
  \begin{aligned}
  \sum_{a\in\mathcal A}c(a)
    &=\sum_{a\in\mathcal A}|B_C(a)\cap I(a)|
      =\left|\bigcup_{a\in\mathcal A}\bigl(B_C(a)\cap I(a)\bigr)\right|\\
    &\le |\{i\in J\cap T(U):i>j\}| < |J\cap T(U)|,
  \end{aligned}
\]
contrary to~\eqref{eq:cut} for $U$.

Thus some state $C$ reachable from $C_0$ satisfies $v_j\in R_C$.
Following the corresponding reroutings and then adding a
$(u,v_j)$-path in $D_C$ gives an admissible family $P_j,\ldots,P_m$.
Starting with the empty family and applying this argument for
$j=m,m-1,\ldots,1$ yields the family required in~\eqref{eq:path}.
\qed

\section{Restrictions on initial segments of the index set}\label{sec:sets}

Suppose that for each $a\in A(D)$ we have $I(a)=\num{h(a)}$ for
some $h(a)\in\num m$. For a source side $S$ and $1\le q\le m$, put
$d_q(S)=|\num q\cap T(S)|$ and let $C_q(S)$ denote the sum of
the capacities of the arcs $a\in\out_D(S)$ with $h(a)\le q$.

\begin{corollary}\label{cor:initial}
Let $D,u,v_1,\ldots,v_m$ be as in \resultref{thm:main}. For each
$a\in A(D)$, let $h(a)\in\num m$ and let $c(a)$ be a positive
integer. Suppose that each source side $S$ admits a $q\in\num m$ with
\begin{equation}\label{eq:initial}
    0<d_q(S)\le C_q(S).
\end{equation}
Then there are $(u,v_i)$-paths $P_i$, $1\le i\le m$, such that
each arc $a$ lies on at most $c(a)$ of $P_1,\ldots,P_{h(a)}$.
\end{corollary}

\begin{proof}
Put $I(a)=\num{h(a)}$ for each arc $a$. For a source side $S$,
choose $q$ as in~\eqref{eq:initial} and let $J=\num q$.
Since $d_q(S)>0$, we have $\min T(S)\in J$. Also, $I(a)\subseteq J$
if and only if $h(a)\le q$. The result follows from
\resultref{thm:main}.
\end{proof}

In fact, in this case the two cut conditions are equivalent.
Given $J$ as in \resultref{thm:main}, let $p$ be the largest
integer in $\{0,\ldots,m\}$ with $\num p\subseteq J$.
Put $q=\max\{p,\min T(S)\}$. Every arc counted
on the left of~\eqref{eq:cut} has $h(a)\le p$. Moreover, every
element of $\num q\cap T(S)$ belongs to $J$. Thus
$C_q(S)\ge |J\cap T(S)|\ge d_q(S)>0$.

For a common sink $v$, we have $d_q(S)=q$ for every source side $S$.
In particular, let $H,L$ be a partition of $A(D)$ and let
$1\le r\le m$. Take $c(a)=1$ for every $a$, $h(a)=m$ for $a\in H$
and $h(a)=r$ for $a\in L$. For each source side $S$, we have
$C_q(S)=0$ for $q<r$, $C_q(S)=|\out_D(S)\cap L|$ for $r\le q<m$,
and $C_m(S)=|\out_D(S)|$. Since $d_q(S)=q$, it suffices to consider
$q=r$ and $q=m$. Thus condition~\eqref{eq:initial} reduces to
\begin{equation}\label{eq:two}
    |\out_D(S)\cap L|\ge r \qquad\text{or}\qquad |\out_D(S)|\ge m.
\end{equation}
When $r=m$, the first inequality implies the second.
If~\eqref{eq:two} holds for every source side $S$, \resultref{cor:initial}
yields $m$ \uvpaths\ of which the first $r$ are arc-disjoint, and no two
of the $m$ paths have an arc of $H$ in common.

\begin{remark}
Condition~\eqref{eq:two} is not necessary. Let $D$ consist of two
parallel arcs $a,b$ from $u$ to $v$, where $L=\{a\}$ and $H=\{b\}$.
Take $m=3$ and $r=2$. The paths consisting of $a,b,a$, respectively,
have the required property, whereas $S=\{u\}$ does not
satisfy~\eqref{eq:two}.
\end{remark}

For the proof of \resultref{cor:BH} we record an equivalent form of
the cut condition when $v_1=\cdots=v_m=v$. In this case a source side
$S$ contains $u$ and omits $v$, so $T(S)=\num m$ and $\min T(S)=1$.
Consequently,~\eqref{eq:cut} asks for a set $J$ containing $1$ for
which the arcs leaving $S$ with $I(a)\subseteq J$ have total capacity
at least $|J|$. Equivalently, for each such $S$ there is a set
$B\subseteq\out_D(S)$ with
\begin{equation}\label{eq:union}
   \sum_{a\in B}c(a)\ge
   \left|\{1\}\cup\bigcup_{a\in B} I(a)\right|.
\end{equation}
Indeed, given $J$ as in~\eqref{eq:cut}, let $B$ consist of the arcs
counted on its left-hand side. Since $1\in J$ and $I(a)\subseteq J$
for each $a\in B$, the set on the right of~\eqref{eq:union} is
contained in $J$. Its cardinality is thus at most $|J|$, which is at
most the total capacity of $B$. Conversely, given $B$ as in~\eqref{eq:union},
take $J=\{1\}\cup\bigcup_{a\in B}I(a)$. Every arc of $B$ now contributes
to the sum in~\eqref{eq:cut}, so this sum is at least $|J|$.

\section{Proof of \autoref{cor:BH}}\label{sec:mixed}

We first use \resultref{thm:main} to find edge-disjoint \uvpaths\
with a prescribed restriction at each internal vertex. The indices
subject to this restriction may vary from vertex to vertex. In
\resultref{cor:BH} we take the first $k+1$ indices at every vertex
other than $u$ and $v$.

\begin{lemma}\label{lem:vertex}
Let $u$ and $v$ be distinct vertices of a graph $G$ and let $m$ be a positive
integer. For each $w\in V(G)\setminus\{u,v\}$, let $I(w)\subseteq\num m$.
Suppose that for every separating pair $(X,F)$ for $u$ and $v$ with
$|X|+|F|<m$ there is a nonempty set $Y\subseteq X$ such that
\begin{equation}\label{eq:vertex}
    \left|\{1\}\cup\bigcup_{w\in Y}I(w)\right|\le |Y|.
\end{equation}
Then $G$ contains $m$ pairwise edge-disjoint \uvpaths\ $P_1,\ldots,P_m$
such that for every $w\in V(G)\setminus\{u,v\}$ at most one of the
paths $P_i$ with $i\in I(w)$ contains $w$.
\end{lemma}

\begin{proof}
Replacing an edge by two opposite arcs would allow two paths to use
the same edge in opposite directions. We therefore construct a digraph
$D$ in which both traversals require a common arc.

Split each vertex $w\in V(G)\setminus\{u,v\}$ into $w^-$ and $w^+$
and add the arc $w^-w^+$, called a \emph{split arc}. Leave $u$ and
$v$ unsplit and write $u^-=u^+=u$ and $v^-=v^+=v$.
For each edge $e=xy$, introduce two new vertices $a_e,b_e$ and the
five arcs $x^+a_e$, $y^+a_e$, $a_eb_e$, $b_ex^-$ and $b_ey^-$.
Thus the two directions of traversal of $e$ correspond to the
segments $x^+a_eb_ey^-$ and $y^+a_eb_ex^-$, both of which contain
$a_eb_e$ (Figure~\ref{fig:edge}).

Give every arc capacity one. Put $I(w^-w^+)=I(w)$ for each split
arc and $I(a)=\num m$ for every other arc. Thus every path using
$a_eb_e$ counts towards its capacity. At $w$, the arc
$w^-w^+$ is the only arc leaving $w^-$ and the only arc entering
$w^+$. Hence every directed \uvpath\ meeting either copy of $w$
uses this arc, and only paths with indices in $I(w)$ count towards
its capacity.

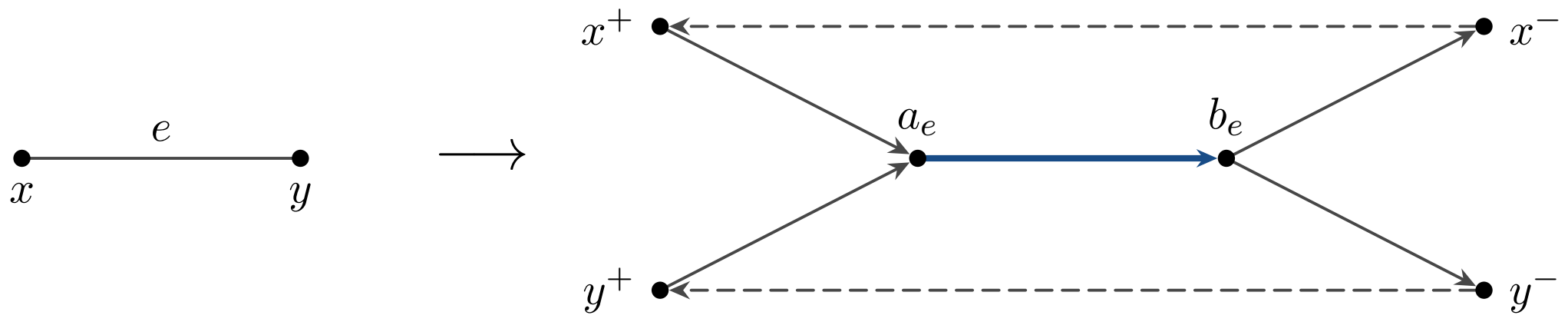
\begin{figure}[!htbp]
\centering
\begin{tikzpicture}[font=\small]
  \draw[edge line] (0,0) node[vertex] {} -- node[above] {$e$}
                   (2.4,0) node[vertex] {};
  \node[below=2pt] at (0,0) {$x$};
  \node[below=2pt] at (2.4,0) {$y$};
  \node at (3.96,0) {\large$\longrightarrow$};
  \begin{scope}[xshift=5.5cm,y=1.32cm]
    \coordinate (xp) at (0,.86);
    \coordinate (yp) at (0,-.86);
    \coordinate (xm) at (7.1,.86);
    \coordinate (ym) at (7.1,-.86);
    \coordinate (a) at (2.22,0);
    \coordinate (b) at (4.88,0);
    \foreach \start/\finish in {xp/a,yp/a,b/xm,b/ym}
      \draw[edge line,directed] (\start)--(\finish);
    \draw[directed,draw=routeblue,line width=1.55pt] (a)--(b);
    \foreach \start/\finish in {xm/xp,ym/yp}
      \draw[edge line,directed,dash pattern=on 4pt off 2.5pt]
          (\start)--(\finish);
    \foreach \name in {xp,yp,xm,ym,a,b}
      \node[vertex] at (\name) {};
    \node[left=2pt] at (xp) {$x^+$};
    \node[left=2pt] at (yp) {$y^+$};
    \node[right=2pt] at (xm) {$x^-$};
    \node[right=2pt] at (ym) {$y^-$};
    \node[above=1.5pt] at (a) {$a_e$};
    \node[above=1.5pt] at (b) {$b_e$};
  \end{scope}
\end{tikzpicture}
\caption{The construction for $e=xy$ with $x,y\notin\{u,v\}$.
The directed paths representing the two possible traversals of $e$
share the arc $a_eb_e$.}
\label{fig:edge}
\end{figure}

To verify the cut condition, let $S$ be a source side for $u$ and
the common sink $v$. Put $X=\{w\in V(G)\setminus\{u,v\}:w^-\in S,\,w^+\notin S\}$.
The split arcs leaving $S$ correspond exactly to the vertices of $X$.
Deleting $X$ also removes all edges incident with $X$. Let $F$ consist
of those edges of $G-X$ for which at least one of the five corresponding
arcs leaves $S$.

We claim that $(X,F)$ separates $u$ from $v$. Suppose that $G-X-F$ contains a \uvpath\ $P$. Traverse $P$ from $u$ to $v$ and replace each edge $e=xy$ traversed from $x$ to $y$ by $x^+a_eb_ey^-$. At each internal vertex $w$ of $P$, join the segment ending at $w^-$ to the one starting at $w^+$ by the split arc $w^-w^+$. This gives a directed \uvpath\ $Q$ in $D$. Each internal vertex of $P$ lies outside $X$, so none of the split arcs on $Q$ leaves $S$. Also, each edge of $P$ belongs to $E(G-X)\setminus F$, so none of its five arcs leaves $S$. Thus $Q$ uses no arc of $\out_D(S)$. This is impossible, since the first vertex of $Q$
outside $S$ must be preceded by a vertex in $S$.

For each $e\in F$, select one of the corresponding arcs that leave $S$, even if several do. Since each edge has its own vertices $a_e,b_e$, the selected arcs are distinct even for parallel edges. Together with the $|X|$ split arcs leaving $S$, they give
\begin{equation}\label{eq:read}
    |\out_D(S)|\ge |X|+|F|.
\end{equation}

Suppose first that $|X|+|F|\ge m$. Take $J=\num m$. Every arc leaving $S$ contributes one to the sum in~\eqref{eq:cut}. By \eqref{eq:read} this sum is at least $m=|J\cap T(S)|$.

Suppose next that $|X|+|F|<m$. Choose a nonempty $Y\subseteq X$ as in~\eqref{eq:vertex}. We use only the split arcs in $B=\{w^-w^+:w\in Y\}$. They all leave $S$, and their total capacity is $|Y|$. Since $I(w^-w^+)=I(w)$, the set $J=\{1\}\cup\bigcup_{a\in B}I(a)$ has size at most $|Y|$ by~\eqref{eq:vertex}. This proves~\eqref{eq:union} for $B$. In particular, the arcs of $B$ alone contribute at least $|J|=|J\cap T(S)|$ to the sum in~\eqref{eq:cut}. In both cases $1\in J$, as required.

By \resultref{thm:main}, $D$ contains directed \uvpaths\ $Q_1,\ldots,Q_m$ satisfying~\eqref{eq:path}. We show how to recover a \uvpath\ $P_i$ in $G$ from each $Q_i$. Whenever $Q_i$ reaches $a_e$ from $x^+$, it must next visit $b_e$ and then either $x^-$ or $y^-$, where $e=xy$. The first possibility would repeat a vertex. Indeed, if $x$ is split, $x^-$ immediately precedes $x^+$ on $Q_i$, and if $x$ is a terminal, $x^-=x^+=x$. Thus $Q_i$ continues to $y^-$.

Replace each such segment by the edge $e$ traversed from $x$ to $y$, and identify the consecutive vertices $w^-,w^+$ with $w$ at each split arc. A second visit to $w$ would require a second occurrence of $w^-w^+$ on $Q_i$. The terminals occur only at the ends of $Q_i$, so the resulting $P_i$ is a path.

If two paths shared an edge $e$, their directed paths would both use $a_eb_e$, even if they traversed $e$ in opposite directions. Since $I(a_eb_e)=\num m$ and $c(a_eb_e)=1$, this would violate \eqref{eq:path}. Thus the paths are pairwise edge-disjoint. Likewise, if $P_i$ and $P_j$ met at $w$ for distinct $i,j\in I(w)$, then $Q_i$ and $Q_j$ would both count towards the unit capacity of $w^-w^+$, again contradicting~\eqref{eq:path}.
\end{proof}

\begin{proof}[Proof of \autoref{cor:BH}]
Put $m=k+\ell$ and $r=k+1$. Since $\ell\ge1$, we have $1\le r\le m$. We wish to apply \resultref{lem:vertex} with $I(w)=\num r$ for every $w\ne u,v$. For any nonempty $Y$, the union in~\eqref{eq:vertex} is then $\num r$, which already contains $1$. It therefore suffices to show that every separating pair $(X,F)$ with $|X|+|F|<m$ has at least $r$ vertices in $X$. Equivalently, whenever $|X|\le k$, we must have
\begin{equation}\label{eq:mixed}
    |X|+|F|\ge k+\ell.
\end{equation}

Suppose, to the contrary, that $(X,F)$ is a separating pair with $|X|\le k$ and $|X|+|F|<k+\ell$. If $|F|\le\ell$, at least one of $|X|\le k$ and $|F|\le\ell$ is strict, contrary to the definition of a connectivity pair. Hence $|F|>\ell$. We shall replace the deletion of $|F|-\ell$ edges by the deletion of at most that many vertices, without deleting $u$ or $v$.

By the definition of a connectivity pair, there is a separating pair $(X_0,F_0)$ with $|X_0|=k$ and $|F_0|=\ell$. Every edge joining $u$ and $v$ survives the deletion of $X_0$ and by itself forms a \uvpath. Thus all such edges belong to $F_0$, so there are at most $\ell$ of them, counting parallel edges separately.

It follows that we can choose a set $F_1\subseteq F$ of exactly
$|F|-\ell$ edges, none of which joins $u$ and $v$. For each
$e\in F_1$, choose an end $x_e\notin\{u,v\}$ and put
$X'=X\cup\{x_e:e\in F_1\}$. Distinct edges may have the same
chosen end, so $|X'|\le |X|+|F_1|=|X|+|F|-\ell<k$.

Let $F'=F\cap E(G-X')$. Deleting $X'$ removes every edge of $F_1$, so $F'\subseteq F\setminus F_1$ and $|F'|\le\ell$. Every edge of $F$ either has an end in $X'$ or belongs to $F'$. Since $X\subseteq X'$, the graph $G-X'-F'$ is a subgraph of $G-X-F$ and hence contains no \uvpath. Thus $(X',F')$ is a separating pair with $|X'|<k$ and $|F'|\le\ell$, a contradiction. This proves~\eqref{eq:mixed}.

It follows from~\eqref{eq:mixed} that every separating pair $(X,F)$ with $|X|+|F|<m$ satisfies $|X|\ge k+1=r$. Hence $Y=X$ is nonempty and satisfies~\eqref{eq:vertex}, since its left-hand side is $|\num r|=r\le |Y|$.

For a source side $S$ in the proof of \resultref{lem:vertex}, if $|X|+|F|\ge m$, then~\eqref{eq:read} gives at least $m$ arcs leaving $S$ and we take $J=\num m$. Otherwise at least $r$ split arcs leave $S$, each with index set $\num r$, so $J=\num r$ suffices.

By \resultref{lem:vertex} we obtain $k+\ell$ pairwise edge-disjoint \uvpaths\ $P_1,\ldots,P_m$. At each $w\ne u,v$ at most one of $P_1,\ldots,P_r$ contains $w$, since $I(w)=\num r$. Thus the first $k+1$ paths in this same family are pairwise internally disjoint.
\end{proof}

\begin{remark}
In general, the restrictions in \resultref{lem:vertex} cannot be enforced solely by bounding, for each $w\ne u,v$, the number of paths through $w$ in an initial segment of a common ordering of the paths, even if the paths may subsequently be renumbered. In the following example, for every choice of such bounds admitting four edge-disjoint \uvpaths, there is a family of four edge-disjoint \uvpaths\ that satisfies the bounds but violates the restrictions given by the sets $I(w)$
under every numbering.

Take nine pairwise disjoint sets $\{u\},A_1,B_2,A_2,B_3,A_3,B_4,A_4,\{v\}$ in this order, where $|A_i|=4$ and $|B_j|=3$. Form $G$ by joining all pairs of vertices in consecutive sets and adding no other edges. Let $m=4$ and put $I(w)=\num4$ for $w\in A_i$ and $I(w)=\num4\setminus\{j\}$ for
$w\in B_j$.

Let $(X,F)$ be a separating pair with $|X|+|F|<4$. If each $B_j\setminus X$ is nonempty, fix a vertex in each of these three sets. By choosing $4-|X|$ distinct vertices in each $A_i\setminus X$, we obtain $4-|X|$ edge-disjoint \uvpaths\ in $G-X$ through the three fixed vertices, a contradiction. Thus $B_j\subseteq X$ for some $j$. Taking $Y=B_j$ gives~\eqref{eq:vertex}. By \resultref{lem:vertex} there are four edge-disjoint \uvpaths\ such that, for each $j=2,3,4$, the three paths other than $P_j$ are pairwise disjoint on $B_j$. See Figure~\ref{fig:three}.

\begin{figure}[!htbp]
\centering
\begin{tikzpicture}[font=\small,x=1.78cm,y=.77cm,line join=round,line cap=round]
  \coordinate (u) at (0,0);
  \coordinate (v) at (8,0);
  \foreach \i in {1,2,3,4}{
    \foreach \k in {1,2,3,4}{
      \coordinate (a\i\k) at (2*\i-1,2.5-\k);
    }
    \node at (2*\i-1,2.01) {$A_{\i}$};
  }
  \foreach \j/\i in {2/1,3/2,4/3}{
    \foreach \k in {1,2,3}{
      \coordinate (b\j\k) at (2*\i,2-\k);
      \foreach \l in {1,2,3,4}{
        \draw[black!24,line width=.47pt] (a\i\l)--(b\j\k)--(a\j\l);
      }
    }
    \node at (2*\i,2.01) {$B_{\j}$};
  }
  \draw[routeblue,line width=1.42pt] (u)--(a12)--(b21)--(a22)--(b32)--(a33)--(b43)--(a43)--(v);
  \draw[routered,line width=1.42pt] (u)--(a11)--(b21)--(a21)--(b31)--(a31)--(b41)--(a41)--(v);
  \draw[teal!86!black,line width=1.42pt] (u)--(a13)--(b22)--(a23)--(b32)--(a32)--(b42)--(a42)--(v);
  \draw[orange!72!black,line width=1.42pt] (u)--(a14)--(b23)--(a24)--(b33)--(a34)--(b43)--(a44)--(v);
  \foreach \i in {1,2,3,4}{
    \foreach \k in {1,2,3,4}{\node[vertex] at (a\i\k) {};}
  }
  \foreach \j in {2,3,4}{
    \foreach \k in {1,2,3}{\node[vertex] at (b\j\k) {};}
  }
  \foreach \p/\i/\k in {1/2/3,2/1/1,3/3/2,4/4/4}{
    \node[fill=white,inner sep=.6pt] at ([xshift=-13pt]a1\i) {$P_{\p}$};
    \node[fill=white,inner sep=.6pt] at ([xshift=13pt]a4\k) {$P_{\p}$};
  }
  \node[vertex] at (u) {}; \node[left=2pt] at (u) {$u$};
  \node[vertex] at (v) {}; \node[right=2pt] at (v) {$v$};
\end{tikzpicture}
\caption{Four edge-disjoint paths. For $j=2,3,4$, only $P_1$ and
$P_j$ have a common vertex in $B_j$.}
\label{fig:three}
\end{figure}
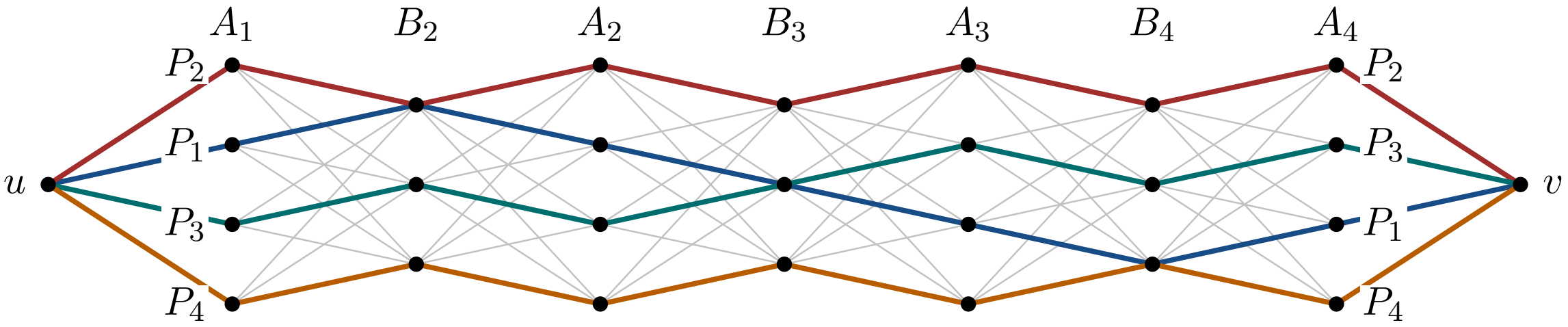

For each $w\ne u,v$, let $1\le h(w)\le4$ and $c(w)\ge1$ be integers. Suppose there are four edge-disjoint \uvpaths\ such that at most $c(w)$ of the first $h(w)$ paths contain $w$ for every $w\ne u,v$. Since every path meets each $B_j$, some $w_j\in B_j$ lies on at least
two paths. Hence either $h(w_j)<4$ or $c(w_j)\ge2$.

Choose four new paths, using distinct vertices of each $A_i$. In each $B_j$ let the first and fourth paths use $w_j$ and let the other two use the remaining two vertices, one each. These paths are edge-disjoint and satisfy the restrictions given by $h$ and $c$. Renumber the paths arbitrarily and let $\alpha$ and $\beta$ be the new indices of the paths originally numbered $1$ and $4$, respectively. These two paths meet at each of $w_2,w_3,w_4$. Choose $j\in\{2,3,4\}\setminus\{\alpha,\beta\}$. Then both $\alpha$ and $\beta$ belong to $I(w_j)=\num4\setminus\{j\}$, contrary to the restriction at $w_j$.
\end{remark}

\section{Applications to edge-disjoint paths}\label{sec:more}

We first strengthen \resultref{cor:BH} by considering the vertices at which two paths may meet. For a subgraph $H$ of $G$ containing $u,v$, let $\lambda_H(u,v)$ denote the minimum number of edges of $H$ whose deletion separates $u$ from $v$.

\begin{corollary}\label{cor:local}
Let $u$ and $v$ be distinct vertices of a graph $G$, and let $m$ be an integer with $1\le m\le\lambda_G(u,v)$. Let $\mathcal B_m$ be the family of all inclusion-minimal sets $X\subseteq V(G)\setminus\{u,v\}$ satisfying $|X|+\lambda_{G-X}(u,v)<m$. For each $w\ne u,v$, let $q(w)$ be the minimum size of a member of $\mathcal B_m$ containing $w$. If no such member exists, put $q(w)=m$. Then $G$ contains $m$ pairwise edge-disjoint \uvpaths\ $P_1,\ldots,P_m$ such that for each $w\ne u,v$ at most one of $P_1,\ldots,P_{q(w)}$ contains $w$.
\end{corollary}

\begin{proof}
Since $\lambda_G(u,v)\ge m$, every $Y\in\mathcal B_m$ satisfies $1\le |Y|<m$. Hence $1\le q(w)\le m$ for every $w\ne u,v$. Put $I(w)=\num{q(w)}$ for each $w\ne u,v$. Let $(X,F)$ be a separating pair with $|X|+|F|<m$. Since $\lambda_{G-X}(u,v)\le |F|$, there exists $Y\in\mathcal B_m$ with $Y\subseteq X$. For each $w\in Y$, we have $q(w)\le |Y|$. Thus~\eqref{eq:vertex} holds, and the result follows from \resultref{lem:vertex}.
\end{proof}

To see how \resultref{cor:local} strengthens \resultref{cor:BH}, let $(k,\ell)$ be a connectivity pair for $u$ and $v$ with $\ell\ge1$, and put $m=k+\ell$. By~\eqref{eq:mixed}, we have $|X|+\lambda_{G-X}(u,v)\ge m$ for every $X\subseteq V(G)\setminus\{u,v\}$ with $|X|\le k$. Taking $X=\emptyset$ gives $\lambda_G(u,v)\ge m$. Moreover, every member of $\mathcal B_m$ has cardinality at least $k+1$. Let $P_1,\ldots,P_m$ be the paths given by \resultref{cor:local}. If $P_i$ and $P_j$, where $i<j$, have a common internal vertex $w$, then $q(w)<j$. By the definition of $q(w)$, there exists $X\in\mathcal B_m$ such that $w\in X$ and $k+1\le |X|<j$. In particular, $P_1,\ldots,P_{k+1}$ are pairwise internally disjoint.

We next consider the problem of packing a $(u,v)$-$r$-fan together with paths from prescribed vertices to $v$ so that all these paths are pairwise edge-disjoint. For $W\subseteq V(G)\setminus\{v\}$, a \emph{separating pair} for $W$ and $v$ is a pair $(X,F)$ with $X\subseteq V(G)\setminus(W\cup\{v\})$ and $F\subseteq E(G-X)$ such that no vertex of $W$ is joined to $v$ in $G-X-F$.

\begin{corollary}\label{cor:many}
Let $u$ and $v$ be distinct vertices of a graph $G$, and let $r$ and $b$ be positive integers. Let $y_1,\ldots,y_b$ be not necessarily distinct vertices of $G$ other than $u$ and $v$. Suppose that the following hold.
\begin{itemize}
\setlength{\itemsep}{1pt}
\setlength{\parskip}{0pt}
\item[\rm (i)] $G$ contains a $(u,v)$-$r$-fan.
\item[\rm (ii)] $G$ contains $b$ pairwise edge-disjoint paths
$Q_1,\ldots,Q_b$, where $Q_i$ is a $(y_i,v)$-path
for each $i\in\num b$.
\item[\rm (iii)] For every nonempty $K\subseteq\num b$,
each separating pair $(X,F)$ for $\{u\}\cup\{y_i:i\in K\}$
and $v$ with $|X|<r$ satisfies $|X|+|F|\ge r+|K|$.
\end{itemize}
Then $G$ contains a $(u,v)$-$r$-fan $H$ such that
$G-E(H)$ satisfies {\rm (ii)}.
\end{corollary}

\begin{proof}
We first observe that {\rm (iii)} also holds for $K=\emptyset$. Indeed, let $(X,F)$ be a separating pair for $u$ and $v$. By {\rm (i)}, $G$ contains a $(u,v)$-$r$-fan. The $r$ paths of this fan are pairwise internally disjoint and edge-disjoint. Each of them meets $X$ or contains an edge of $F$. Since each vertex of $X$ and each edge of $F$ lies on at most one of these paths, we have $|X|+|F|\ge r$.

Put $m=r+b$. Since all the desired paths have a common endpoint $v$, we shall construct them as directed paths starting at $v$. Let $D$ be the digraph obtained from $G$ by the construction in the proof of \resultref{lem:vertex}, where every vertex other than $u$ and $v$ is split. In particular, each $y_i$ is split into $y_i^-$ and $y_i^+$. Put $c(a)=1$ for every arc $a\in A(D)$, and let $h(a)=r$ if $a$ is a split arc and $h(a)=m$ otherwise.

We shall apply \resultref{cor:initial} to $D$ with source $v$ and sinks $z_1,\ldots,z_m$, where $z_1=\cdots=z_r=u$ and $z_{r+i}=y_i^-$ for each $i\in\num b$. Note that a vertex $y_i$ may be an internal vertex of a \uvpath, in which case the corresponding directed path uses the split arc $y_i^-y_i^+$. On the other hand, a directed path ending at $y_i^-$ does not use this arc.

Let $S$ be an arbitrary source side in $D$, and define $X$ and $F$ as in the proof of \resultref{lem:vertex}. Put $K=\{i\in\num b:y_i^-\notin S\}$. For each $i\in K$, the split arc $y_i^-y_i^+$ does not leave $S$, since its tail lies outside $S$. Hence $y_i\notin X$ for every $i\in K$.

We claim that $G-X-F$ contains no $(v,y_i)$-path for any $i\in K$. Suppose otherwise. Such a path would give a directed $(v,y_i^-)$-path in $D$ by the construction of $D$. By the definitions of $X$ and $F$, none of the arcs on this directed path leaves $S$. This contradicts the fact that $v\in S$ and $y_i^-\notin S$. Similarly, if $u\notin S$, then $G-X-F$ contains no \uvpath.

Since $r<m$, the arcs counted by $C_r(S)$ are precisely the split arcs leaving $S$. Thus $C_r(S)=|X|$. Moreover, by the same counting argument as in~\eqref{eq:read}, we have $C_m(S)=|\out_D(S)|\ge |X|+|F|$.

We distinguish two cases according to whether $u\in S$.

\medskip
\noindent\textbf{Case 1.} $u\notin S$.

In this case, $d_r(S)=r$ and $d_m(S)=r+|K|$. If $|X|\ge r$, then $C_r(S)=|X|\ge r=d_r(S)$. We may therefore assume that $|X|<r$. By the preceding observations, $(X,F)$ is a separating pair for $\{u\}\cup\{y_i:i\in K\}$ and $v$. Applying {\rm (iii)}, which also holds for $K=\emptyset$, we obtain
$C_m(S)\ge |X|+|F|\ge r+|K|=d_m(S)$.

\medskip
\noindent\textbf{Case 2.} $u\in S$.

Since $S$ is a source side and $z_1=\cdots=z_r=u\in S$,
we have $K\ne\emptyset$ and $d_m(S)=|K|$.

Suppose first that $X=\emptyset$. For each $i\in K$, the path $Q_i$ in {\rm (ii)} must contain an edge of $F$, since $G-F$ contains no $(y_i,v)$-path. As the paths $Q_i$, $i\in K$, are pairwise edge-disjoint, these edges are distinct. Consequently, $C_m(S)\ge |F|\ge |K|=d_m(S)$.

It remains to consider the case $X\ne\emptyset$. Put $q=r+\min K$. By the choice of $q$, the vertex $z_q$ is the first sink in the sequence $z_1,\ldots,z_m$ that lies outside $S$. Thus $d_q(S)=1$. Since $q>r$, every split arc leaving $S$ contributes to $C_q(S)$. Hence $C_q(S)\ge |X|\ge1=d_q(S)$.

\medskip
Thus, in either case, there exists $q\in\num m$ such that $0<d_q(S)\le C_q(S)$. Since $S$ was arbitrary, the hypothesis of \resultref{cor:initial} is satisfied.

By \resultref{cor:initial}, there exist directed $(v,z_i)$-paths $P_i$, $i\in\num m$, satisfying the prescribed capacity constraints. Project these paths back to $G$ as in the proof of \resultref{lem:vertex}. For a path ending at $y_i^-$, its projection cannot contain $y_i$ as an internal vertex, since otherwise the directed path would visit $y_i^-$ twice. Hence all the projected paths are simple.

For each edge $e\in E(G)$, we have $h(a_eb_e)=m$. Thus the projected paths are pairwise edge-disjoint. Moreover, since $h(w^-w^+)=r$ for every $w\in V(G)\setminus\{u,v\}$, no two of the first $r$ paths have a common internal vertex. Reversing the projected paths, we obtain a $(u,v)$-$r$-fan $H$ and $b$ pairwise edge-disjoint paths in $G-E(H)$, one from $y_i$ to $v$ for each $i\in\num b$. This completes the proof.
\end{proof}

When $y_1=\cdots=y_b=y$, it suffices to take $K=\num b$ in {\rm (iii)}. In particular, for $r=k+1$ and $b=1$, \resultref{cor:many} gives the result of Johann, Krumke and Streicher~\cite[Theorem~9]{JKS} for three distinct vertices. Indeed, by {\rm (i)}, every separating pair for $\{u,y\}$ and $v$ has at least $k+1$ elements in total. Thus {\rm (iii)} excludes precisely those with $k+1$ elements of which at most $k$ are vertices.

\begingroup
\titlespacing*{\section}{0pt}{1em}{.5em}
\section*{Declaration}

{\linespread{1.08}\small
\noindent\textbf{Declaration of AI use.} The authors used ChatGPT (OpenAI) to assist with language editing and the refinement of the presentation of the manuscript. The authors carefully reviewed and revised all AI-assisted text and take full responsibility for the content of the manuscript.

\noindent\textbf{Conflict of interest.} The authors declare no conflicts of interest.

\noindent\textbf{Data availability.} Data sharing is not applicable
to this paper, as no datasets were generated or analysed during the study.
\par}

\endgroup
\end{document}